\documentclass[11pt]{article}

\usepackage[english]{babel}
\usepackage[T1]{fontenc}
\usepackage{amsfonts}
\usepackage{amsmath}
\usepackage{amssymb}
\usepackage{amsthm}
\usepackage{stmaryrd}
\usepackage{dsfont}
\usepackage{graphicx}
\usepackage{hyperref}
\usepackage{titlesec}
\usepackage{mathabx}
\usepackage{enumitem,tocloft}
\usepackage[top=2cm, bottom=2cm, left=2cm, right=2cm]{geometry}
\usepackage{xcolor}
\usepackage{fourier-orns}
\usepackage[utf8]{inputenc}
\usepackage{bm}
\usepackage{framed}
\usepackage{supertabular}
\hypersetup{linktocpage,breaklinks=true}
\usepackage{csquotes}

\usepackage{titling}

\newcommand{\Z}{\mathbb{Z}}
\newcommand{\N}{\mathbb{N}}
\newcommand{\R}{\mathbb{R}}

\newcommand{\ld}{\mathrm{L}}

\newcommand{\G}{\Gamma}
\newcommand{\g}{\gamma}
\newcommand{\La}{\Lambda}
\newcommand{\la}{\lambda}

\newcommand{\XG}{X_{\G}}
\newcommand{\XL}{X_{\La}}
\newcommand{\jg}{j_{1,\G}}
\newcommand{\jl}{j_{1,\La}}

\newcommand{\shuf}[1]{\mathsf{Shuffler}(#1)}

\newtheorem{theorem}{Theorem}[section]
\newtheorem*{theorem*}{Theorem}

\newtheorem*{corollary*}{Corollary}

\newtheorem{proposition}[theorem]{Proposition}
\newtheorem{lemma}[theorem]{Lemma}

\newtheorem*{claim*}{Claim}
\newtheorem*{fact*}{Fact}

\newenvironment{cproof}{\begin{proof}[Proof of the
		claim]}{\end{proof}}

\newtheorem{theoremletter}{Theorem}

\newtheorem{corollaryletter}[theoremletter]{Corollary}
\newtheorem{propositionletter}[theoremletter]{Proposition}

\theoremstyle{definition}
\newtheorem{definition}[theorem]{Definition}
\newtheorem{remark}[theorem]{Remark}
\newtheorem{question}[theorem]{Question}
\newtheorem{example}[theorem]{Example}

\title{On tail behaviour of cocycles in measure subgroup couplings between amenable groups}

\author{Corentin Correia}

\date{\today}

\begin{document}

	\maketitle

	\abstract Given a measure subgroup coupling between finitely generated amenable groups $\G$ and $\La$, one may ask which functions $\varphi\colon\R_+\to\R_+$ make the associated cocycle $\varphi$-integrable. For finite-to-one couplings, a theorem of Delabie, Koivisto, Le Maître and Tessera provides an upper bound $g_{\G,\La}\colon\R_+\to\R_+$ on such maps, expressed in terms of the isoperimetric profiles $\jg$ and $\jl$ of the groups, namely $g_{\G,\La}=\jg\circ\jl^{-1}$. Without any integrability assumption, we prove that $g_{\G,\La}$ also provides a lower bound for the tail distribution of the cocycle. As a first application, for many pairs of groups, we recover their theorem without requiring the coupling to be finite-to-one. As a second application, we obtain sharper integrability thresholds. More precisely, for maps $\varphi$ of the form $\varphi(t)=f(g_{\G,\La}(t))g_{\G,\La}(t)$, we relate the existence of a $\varphi$-integrable coupling to the integrability of $t\mapsto f(t)/t$ at infinity. For many pairs of groups $\G$ and $\La$, this yields a complete description of the possible integrability levels.
	
	\bigskip
	
	\noindent\textbf{Non-use of AI statement.} No AI was used in this paper.

	\section{Introduction}
	
	We pursue the study of amenable groups under quantitative refinements of orbit equivalence and of weaker versions of orbit equivalence. It follows from a famous theorem due to Ornstein and Weiss that infinite amenable groups lie in the same orbit equivalence class~\cite{ornsteinErgodicTheoryAmenable1980}. To counter this flexibility phenomenon, Delabie, Koivisto, Le Maître and Tessera have strengthened the definition of orbit equivalence and pointed out interactions with the geometry of the groups. They did so in the more general setting of measure equivalence, and even for asymmetric versions such as measure subgroup, measure quotient and measure subquotient. Here we focus on measure subgroup.\par 
	A group action on a measure space is \textit{smooth} if it admits a measurable fundamental domain that intersects every orbit (up to zero measure) exactly once.
	
	\begin{definition}[{\cite[Definition~2.4]{delabieQuantitativeMeasureEquivalence2022}}]
		A \textit{measure subgroup coupling} from a group $\G$ to a group $\La$ is a triple $(\Omega,\XL,\mu)$, where $(\Omega, \mu)$ is a standard Borel measure space equipped with commuting measure-preserving smooth $\G$- and $\La$-actions such that
		\begin{enumerate}
			\item both actions are free;
			\item $\XL$ is a fixed fundamental domain for the $\La$-action;
			\item $\XL$ has finite measure.
		\end{enumerate}
	\end{definition}
	
	\textit{Measure equivalence} is a particular instance of measure subgroup coupling, where we ask $\G$ to admit a fundamental domain $\XG$ of finite measure. \textit{Orbit equivalence} is even stronger and requires $\XG=\XL$. Note that the name \enquote{orbit equivalence} comes from an equivalent definition -- in fact, the original one -- stating that $\G$ and $\La$ admit free probability measure-preserving actions on a standard probability space, sharing the same orbits.\par	
	A measure subgroup coupling comes with a cocycle $c\colon\G\times\XL\to\La$ defined by
	$$c(\g,x)\ast\g\ast x\in\XL$$
	for every $\g\in\G$ and every $x\in\XL$. Note that measure subgroup is the only asymmetric version of measure equivalence which admits a cocycle \enquote{from $\G$ to $\La$}, since measure quotient and measure subquotient couplings do not ask for a free $\La$-action on $\Omega$. This is the main obstacle to extending our results to these notions.\par
	The following definition is a reformulation of~\cite[Definitions~2.15 and 2.20]{delabieQuantitativeMeasureEquivalence2022} in the case of measure subgroup.
	
	\begin{definition}
		Let $\varphi\colon\R_+\to\R_+$ be a non-decreasing function. Let $\G$ and $\La$ be finitely generated groups. We denote by $S_{\G}$ a finite generating set of $\G$, and by $|.|_{\La}$ a right-invariant word metric associated to a finite generating set of $\La$. A measure subgroup coupling from $\G$ to $\La$ is $\varphi$\textit{-integrable} if for every $s\in S_{\G}$, there exists a positive constant $C_s>0$ such that
		$$\int_{X_{\La}}{ \varphi\left( \frac{|c(s,x)|_{\La}}{C_s} \right) \mathrm{d}\mu(x)}<\infty.$$
	\end{definition}
	
	In contrast to Ornstein-Weiss theorem, Delabie, Koivisto, Le Maître and Tessera have proved that this quantitative refinement interacts with the geometry of finitely generated amenable groups, using the notion of \textit{isoperimetric profile}. Given a finitely generated group $\G$, its isoperimetric profile is the map
	$$\jg\colon n\in\N\mapsto\sup{\left\{\frac{|A|}{|\partial_{\G}A|}\ \middle |\ A\subset\G,\ |A|\leq n\right\}},$$
	where $\partial_{\G}A$ denotes the \textit{boundary} of a subset $A\subset \G$, defined by
	$$\partial_{\G}A=\{(\g,s\g)\in \G\times \G\mid \g\in A,\ s\in S_{\G},\ s\g\not\in A\}.$$
	Note that $|\partial_{\G}(A)|=\sum_{s\in S_{\G}}{|A\setminus sA|}$. The isoperimetric profile can be understood as a measurement of the amenability of a group, so this quasi-isometry invariant is particularly relevant for distinguishing between finitely generated amenable groups. A few examples are provided in Example~\ref{ex:profileDKLMT} below.\par	
	The following statement requires an additional assumption which is not needed for measure equivalence. Given an integer $m\geq 1$, we say that a measure subgroup coupling from $\G$ to $\La$ is \textit{at most $m$-to-one} if for every $\la\in\La$ and for every $x\in\XL$, the cardinality of $\{\g\in\G\mid c(\g,x)=\la\}$ is at most $m$. This is a reformulation of~\cite[Definition~4.1]{delabieQuantitativeMeasureEquivalence2022}.
	
	\begin{theorem}[{\cite[Theorem~4.4]{delabieQuantitativeMeasureEquivalence2022}}]\label{th:DKLMT}
		Let $\varphi\colon\R_+\to\R_+$ be a non-decreasing function such that $t\mapsto t/\varphi(t)$ is non-decreasing. Let $\G$ and $\La$ be finitely generated amenable groups. If there exists an at most $m$-to-one $\varphi$-integrable measure subgroup coupling from $\G$ to $\La$, then $\varphi\circ\jl\preccurlyeq\jg$.
	\end{theorem}
	
	The symbol $\preccurlyeq$ denotes the \textit{asymptotic domination} between maps $\R_+\to\R_+$. We write $f\preccurlyeq g$ if there exists positive constants $C,D>0$ such that $f(t)\leq C g(Dt)$ for sufficiently large $t\geq 0$. We say that the functions $f$ and $g$ are \textit{asymptotically equivalent}, denoted $f\simeq g$, if $f\preccurlyeq g$ and $g\preccurlyeq f$. Note that isoperimetric profiles are defined on $\N$, but they can be extended to increasing functions on $\R_+$, and the asymptotic equivalence class does not depend on the choice of the extension. Here are examples of isoperimetric profiles, with applications of Theorem~\ref{th:DKLMT}.
	
	\begin{example}\label{ex:profileDKLMT}
		If $\G$ and $\La$ are groups of polynomial growth of degrees $d+\ell$ and $d$ respectively, with integers $d,\ell\geq 1$, then $\jg(t)\simeq t^{\frac{1}{d+\ell}}$ and $\jl(t)\simeq t^{\frac{1}{d}}$. Then, Theorem~\ref{th:DKLMT} asserts that any map $\varphi$ as in the statement satisfies $\varphi(t)\underset{t\to\infty}{=}O(t^{\frac{d}{d+\ell}})$.
		
		Let $\La=\Z$ and $\G$ be the lamplighter $(\Z/2\Z)\wr\Z$, namely the semi-direct product $\left(\bigoplus_{\Z}{\Z/2\Z}\right)\rtimes\Z$. Since $\jg(t)\simeq\log{t}$, we get $\varphi(t)\underset{t\to\infty}{=}O(\log{t})$.
	\end{example}
	
	In the examples above, what allows to replace $\preccurlyeq$ by O is \textit{Assumption}~$(\star)$. We say that a function $f\colon\R_+\to\R_+$ satisfies Assumption~$(\star)$ if for every positive constant $C>0$,
	$$f(Cx)=O(f(x)).$$
	This assumption has many other advantages. First, Assumption~$(\star)$ is invariant under asymptotic equivalence. Second, if $f\simeq f'$ and $g\simeq g'$, with non-decreasing maps $f$ and $f'$ satisfying Assumption~$(\star)$, then $f\circ g\simeq f'\circ g'$. As in~\cite{erschlerIsoperimetricProfilesFinitely2003,correiaIsoperimetricProfilesLamplighterlike2025}, we will apply this last property to $f=\jg$. Indeed, Mukherjee~\cite{mukherjeeExactMonotoneIsoperimetric2026} recently proved that isoperimetric profiles satisfy Assumption~$(\star)$. This is a corollary of the following precise estimate: there exists a positive constant $C>0$ such that $\jg(t)\leq C\frac{t}{s}\jg(s)$ for every $t\geq s\geq 0$. The latter also implies that $t\mapsto t/\jg(t)$ is asymptotically equivalent to the increasing map $t\mapsto \sup_{s\in [0,t]}{\frac{s}{\jg(s)}}$. We gather all these properties in the following statement, that we will use many times in this paper.
	
	\begin{theorem}[{\cite[Theorem~3.2]{mukherjeeExactMonotoneIsoperimetric2026}}]\label{th:mukherjee}
		For every infinite, finitely generated, amenable group $\G$, its isoperimetric profile $\jg$ satisfies Assumption~$(\star)$ and the map $t\mapsto t/\jg(t)$ is asymptotically equivalent to an increasing map.
	\end{theorem}
	
	\paragraph{Conventions. }If $\G$ is a finitely generated group, $S_{\G}$ will always refer to a \textbf{symmetric} finite generating set of $\G$, and $|.|_{\G}$ will be the word-length metric associated to $S_{\G}$. Throughout the paper, the associated distance $d_{\G}$ is \textbf{right}-invariant, namely $d_{\G}(\g,\g')=|\g\g'^{-1}|_{\G}$. In view of our definition of the boundary of a set, we only consider \textbf{left}-F\o lner sequences. Finally, we always consider maps defined on $\R_+$, although they are often not defined on positive real numbers close to $0$, for instance $\log\circ\log$. Since the only thing that matters is the behaviour at infinity, $\log\circ\log$ must be understood as a map $f\colon\R_+\to\R_+$ such that $f(t)=\log{\log{t}}$ for sufficiently large enough real numbers $t$.
	
	\paragraph{Connections with related work.} The content of the paper relies on a considerable generalization of~\cite{jiaoSharpIteratedlogarithmicThresholds2026}, particularly of their methods. Further details are provided throughout the presentation of our statements. \textit{Very} recently, and independently of both our work and that of~\cite{jiaoSharpIteratedlogarithmicThresholds2026}, Kravaris and Recke~\cite{kravarisRandomSpanningLine2026} have obtained related results arising from their study of spanning lines in infinite, finitely generated, amenable groups. Although the applications of their work to quantitative orbit equivalence are covered by our more general statements below, their approach is different from ours and offers a promising perspective for further investigations on this topic.
	
	\paragraph{Tail behaviour of the cocycle. }We start with the following observation. Let $\varphi\colon\R_+\to\R_+$ be a non-decreasing map, and let us consider a $\varphi$-integrable measure subgroup coupling from $\G$ to $\La$, with the cocycle $c\colon \G\times\XL\to\La$. By Markov's inequality, we have $\mu(|c(s,.)|_{\La}\geq n)\preccurlyeq \frac{1}{\varphi(n)}$ for every $s\in S_{\G}$.\par 
	While the integrability level of a cocycle gives an upper bound on its tail, we now wonder whether the geometry of the groups imposes a lower bound. The following theorem provides an answer, without any integrability assumption. It relies on Lemmas~\ref{lem:distance},~\ref{lem1thA} and~\ref{lem2thA} which completely generalize~\cite[Lemmas~3.2 and~3.3]{jiaoSharpIteratedlogarithmicThresholds2026} to finitely generated amenable groups. The aforementioned paper is very specific to free abelian groups, as it considers tilings of these groups by cubes, whereas amenability plays a central role in our approach.
	
	\begin{theoremletter}\label{th1}
		Let $\G$ and $\La$ be infinite, finitely generated, amenable groups. Let $(\Omega,X_{\La},\mu)$ be a measure subgroup coupling from $\G$ to $\La$, with a cocycle denoted by $c\colon\G\times \XL\to\La$. Then for every $n\geq 1$,
		$$\frac{1}{n}\sum_{k=1}^{n}{\sum_{s\in S_{\G}}{\mu(|c(s,.)|_{\La}\geq k)}}=\sum_{s\in S_{\G}}{\int_{X_{\La}}{\min{\left (1,\frac{|c(s,x)|_{\La}}{n}\right)\mathrm{d}\mu(x)}}}\succcurlyeq \frac{1}{\jg(\jl^{-1}(n))}.$$
	\end{theoremletter}
	
	\bigskip
	
	No integrability assumption is required in this statement. Note that it is only interesting when $\jg(t)\underset{t\to\infty}{=}o(\jl(t))$, otherwise we only learn that $\sum_{k=1}^{n}{\sum_{s\in S_{\G}}{\mu(|c(s,.)|_{\La}\geq k)}}$ is bounded from below by a vanishing sequence. The statement thus means that passing from the geometry of a less amenable and more complicated group $\G$ to a simpler group $\La$ comes at a cost, measured by the $|.|_{\La}$-norm of any cocycle coming from a measure subgroup coupling.\par 
	Compared with this asymptotic lower bound on average, the following corollary provides a pointwise estimate on $\sum_{s\in S_{\G}}{\mu(|c(s,.)|_{\La}\geq k)}$, for integers $k$ in an infinite subset of $\N$.
	
	\begin{corollaryletter}\label{cor1}
		Let $\G$ and $\La$ be infinite, finitely generated, amenable groups. Let $(\Omega,X_{\La},\mu)$ be a measure subgroup coupling from $\G$ to $\La$, with a cocycle denoted by $c\colon\G\times X_{\La}\to\La$.\par 
		Suppose that $\sum_{1\leq k\leq n}{\frac{1}{j_{1,\G}(\jl^{-1}(Dk))}}\underset{n\to\infty}{=}O\left(\frac{n}{j_{1,\G}(\jl^{-1}(Dn))}\right)$ for every positive constant $D>0$. Then there exists positive constants $C',D'>0$ such that the set
		$$I=\left\{k\geq 1\ \middle|\ \sum_{s\in S_{\G}}{\mu(|c(s,.)|_{\La}\geq k)}\geq \frac{C'}{ j_{1,\G}(\jl^{-1}(D' k))}\right\}$$
		satisfies $\displaystyle\frac{|I\cap [1,n]|}{n}\succcurlyeq\frac{1}{j_{1,\G}(\jl^{-1}(n))}$ for every $n\geq 1$.
	\end{corollaryletter}
	
	\bigskip
	
	Note that the condition $\sum_{1\leq k\leq n}{\frac{1}{j_{1,\G}(\jl^{-1}(Dk))}}=O\left(\frac{n}{j_{1,\G}(\jl^{-1}(Dn))}\right)$ remains true if we replace $j_{1,\G}\circ\jl^{-1}$ by any asymptotically equivalent function. This remark is important, since $j_{1,\G}\circ\jl^{-1}$ is only known up to asymptotic equivalence in concrete examples. Moreover, we might often forget the constant $D$ since $\jg\circ\jl^{-1}$ satisfies Assumption~$(\star)$ for plenty examples of groups such that $\jg(t)=o(\jl(t))$ (counter-examples are provided in~\cite[Proposition~10.3]{mukherjeeExactMonotoneIsoperimetric2026}).\par 
	This statement applies when $\jg\circ\jl^{-1}$ has slow growth, for instance $\jg\circ\jl^{-1}(t)\simeq t^\beta/(\log{t})^{\beta'}$, with $\beta\in [0,1)$ and $\beta'\geq 0$, or $\jg\circ\jl^{-1}(t)\simeq\log^{\beta'}$ with $\beta'>0$. More generally, by an integral comparison test and an asymptotic analysis of a divergent integral, one can show that it applies when $t\mapsto t^{-\beta}\jg(\jl^{-1}(t))$ is non-increasing for some $\beta\in [0,1)$. So it applies to many pairs of groups $\G$ and $\La$, such as free abelian groups, or $\G=(\Z/2\Z)\wr\Z$ and $\La=\Z$, etc. However, the condition is not satisfied when $\jg\circ\jl^{-1}(t)\simeq t/\log{t}$, and it occurs when $\G=\Z\wr\Z$ and $\La=(\Z/2\Z)\wr\Z$ for instance.

	\begin{example}
		\sloppy If $\G=\Z^{d+\ell}$ and $\La=\Z^d$, with integers $\ell,d\geq 1$, we get $\sum_{s\in S_{\G}}{\mu(|c(s,.)|_{\La}\geq k)}\succcurlyeq k^{-\frac{d}{d+\ell}}$ on a subset $I\subset\N$ satisfying $\frac{|I\cap [1,n]|}{n}\succcurlyeq n^{-\frac{d}{d+\ell}}$.
	\end{example}
	
	The following result enables us to get an estimate on $\sum_{s\in S_{\G}}{\mu(|c(s,.)|_{\La}\geq k)}$ for every integer $k\geq 1$.
	
	\begin{corollaryletter}\label{cor2}
		Let $\G$ and $\La$ be infinite, finitely generated, amenable groups. Let $(\Omega,X_{\La},\mu)$ be a measure subgroup coupling from $\G$ to $\La$, with a cocycle denoted by $c\colon\G\times X_{\La}\to\La$. Let $(a_n)_{n\geq 1}$ be a sequence of real numbers satisfying $1\leq a_n\leq n$. Then there exists positive constants $C,D>0$ such that
		$$\sum_{s\in S_{\G}}{\mu\left(|c(s,.)|_{\La}\geq\frac{n}{a_n}\right)}\geq\frac{C}{j_{1,\G}(\jl^{-1}(Dn))}-\frac{|S_{\G}|}{a_n}.$$
	\end{corollaryletter}

	\bigskip
	
	To get an asymptotic lower bound on $\left(\sum_{s\in S_{\G}}{\mu(|c(s,.)|_{\La}\geq k)}\right)_{k\geq 1}$, this statement is typically applied to $a_n=2 |S_{\G}|\  j_{1,\G}(\jl^{-1}(Dn))/C$. In light of the following examples of application, the estimates provided by this Corollary seem to be sharp only if the map $\jg\circ\jl^{-1}$ grows sufficiently slowly.
	
	\begin{example}\ 
		\begin{enumerate}
			\item Consider $\G$ a lamplighter group over $\Z$, and $\La=\Z$. In this case, we have $\jg\circ\jl^{-1}(t)\simeq\log{t}$. We apply Corollary~\ref{cor2} to $a_n=2 |S_{\G}|\  j_{1,\G}(\jl^{-1}(Dn))/C$. Moreover, if $k=n/\log{n}$, then the asymptotics of $n$, as $k$ goes to $\infty$, is $k\log{k}$. We thus get $\sum_{s\in S_{\G}}{\mu\left(|c(s,.)|_{\La}\geq k\right)}\succcurlyeq\frac{1}{\log{k}}$. Corollary~\ref{cor1} provided the same estimate, but only for $k$ on a subset of $\N$.
			\item With $\G=\Z^{d+\ell}$ and $\La=\Z^d$, with integers $d,\ell\geq 1$, Corollary~\ref{cor2} is applied to $a_n\simeq n^{\frac{d}{d+\ell}}$. We get $\sum_{s\in S_{\G}}{\mu\left(|c(s,.)|_{\La}\geq k\right)}\succcurlyeq k^{-\frac{d}{\ell}}$. However, one might expect the same lower bound as in Corollary~\ref{cor1}.
			
			\begin{question}
				Is it true that $\sum_{s\in S_{\G}}{\mu\left(|c(s,.)|_{\La}\geq k\right)}\succcurlyeq k^{-\frac{d}{d+\ell}}$?
			\end{question}
		\end{enumerate}
	\end{example}
	
	\begin{remark}
		We cannot expect this kind of estimates on $\mu(|c(s,.)|_{\La}\geq k)$ for individual generators $s$. Indeed, consider the trivial orbit equivalence coupling between $\Z$ and itself, and an orbit equivalence coupling between $\Z^2$ and $\Z$. Taking the product, we get a coupling between $\Z^3=\Z\times\Z^2$ and $\Z^2=\Z\times\Z$, and we denote by $c\colon\Z^3\times X_{\Z^2}\to\Z^2$ the associated cocycle. Then, for a generator $s$ of the factor $\Z$ in $\Z^3=\Z\times\Z^2$, we get $\mu(|c(s,.)|_{\Z^2}\geq 2)=0$.
	\end{remark}

	Here we provide examples where the lower bound $\frac{1}{\jg\circ\jl^{-1}(n)}$ on the tail is sharp. We will provide more examples in Proposition~\ref{prop3}.
	
	\begin{propositionletter}[see Proposition~\ref{prop3}]\label{prop3 intro}
		Let $d,\ell\geq 1$ be integers, let $F$ be a non-trivial finite group. Let $\G$ and $\La$ be among the following groups:
		\begin{enumerate}
			\item $\G$ and $\La$ are polynomial growth groups, of growth degree $d+\ell$ and $d$ respectively;
			\item $\G=F\wr\Z$, $\La=\Z$.
		\end{enumerate}
		Then there exists a measure subgroup coupling from $\G$ to $\La$ such that the underlying cocycle $c\colon\G\times X_{\La}\to\La$ satisfies
		$$\sum_{s\in S_{\G}}{\mu(|c(s,.)|_{\La}\geq k)}\preccurlyeq\frac{1}{\jg\circ\jl^{-1}(k)}.$$
	\end{propositionletter}

	\paragraph{Removing the \enquote{at most $m$-to-one} assumption in Theorem~\ref{th:DKLMT}.}
	
	For many pairs of groups $\G$ and $\La$, the lower bounds in Theorem~\ref{th1} and Corollary~\ref{cor1} enable us to recover the integrability obstruction of Theorem~\ref{th:DKLMT}, without the \enquote{at most $m$-to-one} assumption. However, we either require an additional assumption on $\varphi$, or get a slightly weaker conclusion.\par 
	Using Markov's inequality, the following statement is an immediate consequence of Theorem~\ref{th1} (for the first point) and Corollary~\ref{cor1} (for the second point).
	
	\begin{corollaryletter}\label{cor3}
		Let $\G$ and $\La$ be infinite, finitely generated, amenable groups. Let $\varphi\colon\R_+\to\R_+$ be a non-decreasing map. Let $(\Omega,X_{\La},\mu)$ be a $\varphi$-integrable measure subgroup coupling from $\G$ to $\La$. 
		\begin{enumerate}
			\item If $\frac{1}{n}\sum_{k=1}^{n}{\frac{1}{\varphi(Dk)}}\underset{n\to\infty}{=}O\left(\frac{1}{\varphi(Dn)}\right)$ for every positive constant $D>0$, then $\varphi\preccurlyeq\jg\circ\jl^{-1}$.
			\item If $\frac{1}{n}\sum_{1\leq k\leq n}{\frac{1}{j_{1,\G}(\jl^{-1}(Dk))}}\underset{n\to\infty}{=}O\left(\frac{1}{j_{1,\G}(\jl^{-1}(Dn))}\right)$ for every positive constant $D>0$, then $\varphi(k)\preccurlyeq j_{1,\G}(\jl^{-1}(k))$ on a subset $I\subset\N$ satisfying $|I\cap [1,n]|\succcurlyeq\frac{n}{j_{1,\G}(\jl^{-1}(n))}$.\qed
		\end{enumerate}
	\end{corollaryletter}
	
	\bigskip
	
	As explained after Corollary~\ref{cor1}, we can identify many maps satisfying the assumption of each point. Indeed, if a non-decreasing map $f\colon\R_+\to\R_+$ is such that $t\mapsto t^{-\beta}f(t)$ is eventually non-increasing for some $\beta\in [0,1)$, then $\frac{1}{n}\sum_{k=1}^{n}{\frac{1}{f(k)}}=O(\frac{n}{f(n)})$.
	
	\begin{example}
		Let $\varphi\colon\R_+\to\R_+$ be a non-decreasing map. Here are examples where the assumptions hold.
		\begin{enumerate}
			\item Let $d,\ell\geq 1$ be integers. If there exists a $\varphi$-integrable measure subgroup from $\Z^{d+\ell}$ to $\Z^d$, then there exists a constant $C$ such that $\varphi(k)\leq C k^{\frac{d}{d+\ell}}$ for infinitely many integers $k\geq 1$. Moreover, if the map $\varphi$ is more particularly defined by $\varphi(t)=t^{\beta}$ for some $\beta\in [0,1)$, then $\beta<\frac{d}{d+\ell}$.
			\item If there exists a $\varphi$-integrable measure subgroup from $(\Z/2\Z)\wr\Z$ to $\Z$, then there exists a constant $C$ such that $\varphi(k)\leq C \log{k}$ for infinitely many integers $k\geq 1$. Moreover, if the map $\varphi$ is more particularly defined by $\varphi(t)=(\log{t})^{\beta}$ for some $\beta>0$, then $\beta<1$.
		\end{enumerate}
	\end{example}
	
	\paragraph{Sharp integrability thresholds.} We now turn to the sharpness of integrability thresholds. Theorem~\ref{th:DKLMT} asserts that a finite-to-one measure subgroup coupling is $\varphi$-integrable only if $\varphi(t)=O\left (\jg\circ\jl^{-1}(t)\right)$. Recall that the \enquote{finite-to-one} assumption is not required for the symmetric notion of measure equivalence. We now want to determine a threshold sharper than $\jg\circ\jl^{-1}$.\par 
	In~\cite{correiaAbsenceQuantitativelyCritical2025}, we proved that $\jg\circ\jl^{-1}$-integrability is not possible, we refer the reader to Theorem~B of the aforementioned paper, which is only stated in the setting of measure equivalence but still applies for measure subgroup. It has recently been proved for free abelian groups that $\jg\circ\jl^{-1}$ is not a sharp integrability threshold, in the particular case of measure equivalence~\cite[Theorem~1.3]{jiaoSharpIteratedlogarithmicThresholds2026}. As an example, there is no measure equivalence coupling from $\Z^{d+\ell}$ to $\Z^d$, with integers $d,\ell\geq 1$, such that the corresponding cocycle $\Z^{k+\ell}\times X_{\Z^d}\to\Z^d$ is $\frac{j_{1,\Z^{d+\ell}}\circ j_{1,\Z^{d}}^{-1}}{\log}$-integrable.\par 
	After a complete generalization of~\cite[Lemmas~3.2 and~3.3]{jiaoSharpIteratedlogarithmicThresholds2026}, leading to Theorem~\ref{th1}, we considerably extend~\cite[Lemmas~2.12]{jiaoSharpIteratedlogarithmicThresholds2026}. The latter relies on a decomposition of functions with maps of the form $t\mapsto\min{(1,t/u)}$, for $u>0$. The novelty in Lemma~\ref{lem:intmin} is to consider an integral decomposition with this family of maps. We are then able to state the following.
	
	\begin{theoremletter}\label{th2}
		Let $\G$ and $\La$ be infinite, finitely generated, amenable groups, with $\jg(t)\underset{t\to\infty}{=}o(\jl(t))$. Let $(\Omega,X_{\La},\mu)$ be a measure subgroup coupling from $\G$ to $\La$.\par 
		Let $\varphi\colon\R_+\to\R_+$ be an eventually concave and twice differentiable map satisfying $\varphi'(t)\underset{t\to\infty}{\longrightarrow}0$, and of the form $\varphi(t)=f(g_{\G,\La}(t))g_{\G,\La}(t)$ for sufficiently large $t$, where:
		\begin{enumerate}
			\item $f\colon\R_+\to\R_+$ and $g_{\G,\La}\colon\R_+\to\R_+$ are twice differentiable maps;
			\item $g_{\G,\La}$ is asymptotically equivalent to $\jg\circ\jl^{-1}$ (in particular, $g_{\G,\La}(t)\underset{t\to\infty}{\longrightarrow}\infty)$;
			\item\label{item:alpha} there exists $\alpha>0$ such that $-tg_{\G,\La}''(t)\geq \alpha g_{\G,\La}'(t)$ for sufficiently large $t$, or equivalently $t\mapsto t^{\alpha}g_{\G,\La}'(t)$ is eventually non-increasing;
			\item $f$ is eventually convex, and $f(t)\underset{t\to\infty}{\longrightarrow}0$ (in particular, $f$ is eventually non-increasing).
		\end{enumerate}
		
		If $t\mapsto f(t)/t$ is not integrable at infinity, then the cocycle $\G\times X_{\La}\to\La$ of the coupling is not $\varphi$-integrable.
	\end{theoremletter}
	
	\bigskip
	
	The only substantial restriction in this statement is Condition~\ref{item:alpha}. If $\G=\Z\wr\Z$ and $\La=(\Z/2\Z)\wr\Z$, we get $\jg\circ\jl^{-1}(t)\simeq \frac{t}{\ln{t}}$, where $t\mapsto \frac{t}{\ln{t}}$ does not satisfy this condition. It remains unclear whether one can consider another map, asymptotically equivalent to $\jg\circ\jl^{-1}$ and satisfying this condition.\par 	
	Given a non-decreasing map $\rho\colon\R_+\to\R_+$ such that $t\mapsto t/\rho(t)$ is non-decreasing, Brieussel and Zheng have built in~\cite{brieusselSpeedRandomWalks2021} a finitely generated amenable group $\G$ of exponential growth, called a \textit{diagonal product}, such that $\jg\simeq\rho\circ\log$. In~\cite{escalierBuildingPrescribedQuantitative2024}, Escalier has constructed an explicit orbit equivalence coupling between such a group $\G$ and $\La=\Z$. In this case, we get $\jg\circ\jl^{-1}\simeq\rho\circ\log$. Except in the special case where $\rho$ is concave, it remains unclear whether $\rho\circ\log$ is always asymptotically equivalent to a function satisfying Condition~\ref{item:alpha}.
	
	\begin{remark}
		We can still obtain information for cases that do not work, but it can be done on a case-by-case basis, there is no general statement. For instance, consider groups $\G$ and $\La$ such that $\jg\circ\jl^{-1}(t)\simeq t/\log{t}\eqcolon \varphi(t)$. The proof of Theorem~\ref{th2} first establishes the inequality
		$$\sum_{s\in S_{\G}}{\int_{X_{\La}}{\varphi\left(\frac{|c(s,x)|_{\La}}{K}\right)\mathrm{d}\mu(x)}}\geq C_1C_2\int_{t_0}^{\infty}{ \left( \frac{-u\varphi''(u)}{\varphi(u)} \right) \mathrm{d}u },$$
		for some positive constants $K,C_1,C_2,t_0$, where $c\colon\G\times X_{\La}\to\La$ is the cocycle of a measure subgroup coupling from $\G$ to $\La$. In this case, $-t\varphi''(t)/\varphi(t)\sim 1/(t\log{t})$, so the integrals are infinite. We have thus proved that there is no $\jg\circ\jl^{-1}$-integrable measure subgroup coupling from $\G$ to $\La$, when $\jg\circ\jl^{-1}(t)\simeq t/\log{t}$. Notice that it does not require the \enquote{at most $m$-to-one} assumption.
	\end{remark}
	
	Nevertheless, we can find plenty of examples of maps $g_{\G,\La}$ satisfying Condition~\ref{item:alpha} in Theorem~\ref{th2}. This holds for $g_{\G,\La}(t)=t^{\beta}$, $g_{\G,\La}(t)=\log(t)^{\beta'}$, $g_{\G,\La}(t)=t^{\beta}/\log(t)^{\beta'}$, with $\beta\in [0,1)$ and $\beta'>0$, also for $g_{\G,\La}(t)=\log{\log{t}}$, or even $g_{\G,\La}(t)=\log{\log{\ldots\log{t}}}$, etc. These behaviours are achieved with the following choices of pairs of groups $\G$ and $\La$, among others.
	\begin{itemize}
		\item Groups $\G$ and $\La$ of polynomial growth.
		\item Fixing a group $\La$ of polynomial growth, we can choose $\G=(\Z/2\Z)\wr\Z^k$, $\G=\Z^d\wr\Z^k$, or  an iterated wreath product $\G=(\Z/2\Z)\wr((\Z/2\Z)\wr\Z)$, etc. More generally, we do not have any counter-example with a group $\G$ of superpolynomial growth (diagonal products mentioned above might provide a counter-example).
		\item $\G=(\Z/2\Z)\wr\Z^2$ and $\La=(\Z/2\Z)\wr\Z$, etc.
	\end{itemize}
	
	Plenty of measure subgroup couplings, often orbit equivalence couplings, have been constructed in the literature, with the corresponding cocycle $c\colon \G\times X_{\La}\to\La$ not far from being $\jg\circ\jl^{-1}$-integrable. By \enquote{not far}, we mean with a logarithmic error, since authors proved most of the time that the cocycle can be $\varphi$-integrable with
	$$\varphi(t)=\frac{\jg\circ\jl^{-1}(t)}{(\log{(\jg\circ\jl^{-1})})^{1+\varepsilon}},$$
	for every $\varepsilon>0$. In other words, they consider $f(t)=\frac{1}{(\log{t})^{1+\varepsilon}}$. Now we know that this logarithmic error is optimal, since Theorem~\ref{th2} implies that the corresponding integrability level cannot hold when $\varepsilon\leq 0$. This yields an extension of~\cite[Corollary~1.7]{jiaoSharpIteratedlogarithmicThresholds2026} to many other groups (not only free abelian groups). Moreover, the latter only treats the case of functions $f$ of the form:
	$$t>0\mapsto \frac{1}{\log(t)}\cdot \ldots\cdot\frac{1}{\log^{(k-1)}(t)}\cdot\frac{1}{(\log^{(k)}(t))^{1+\varepsilon}},$$
	where $k\geq 1$ is an integer and $\varepsilon\geq 0$, while we are able to consider a broader family of functions $f$, for instance:
	$$f(t)=e^{\sqrt{\log{\log{t}}}}.$$
	
	This analysis must be carried out separately for each pair of groups $\G$ and $\La$. Proposition~\ref{prop2}, whose statement is partially presented below, is an illustration for some couplings appearing in the literature, such as in~\cite{delabieQuantitativeMeasureEquivalence2022,escalierBuildingPrescribedQuantitative2024,escalierSoficApproximationsQuantitative2025,delabiemathrmLpMeasureEquivalence2025,correiaQuantitativeOrbitEquivalence2026}. The same conclusion is expected to hold for many other couplings.
	
	\begin{propositionletter}[see Proposition~\ref{prop2}]\label{prop2 intro}
		Let $d,\ell\geq 1$ be integers and $F$ a non-trivial finite group. Let $\G$ and $\La$ be among the following groups:
		\begin{enumerate}
			\item $\G$ and $\La$ are polynomial growth groups, of growth degree $d+\ell$ and $d$ respectively;
			\item $\G=F\wr\Z$, $\La=\Z$.
		\end{enumerate}
		Let $\varphi(t)=f(g_{\G,\La}(t))g_{\G,\La}(t)$ as in Theorem~\ref{th2}. Then the following assertions are equivalent:
		\begin{itemize}
			\item there exists a $\varphi$-integrable measure subgroup coupling from $\G$ to $\La$;
			\item $t\mapsto f(t)/t$ is integrable at infinity.
		\end{itemize}
	\end{propositionletter}

\bigskip

	To prove that the constructions carried out in~\cite{delabieQuantitativeMeasureEquivalence2022,escalierBuildingPrescribedQuantitative2024,escalierSoficApproximationsQuantitative2025,delabiemathrmLpMeasureEquivalence2025,correiaQuantitativeOrbitEquivalence2026} provide a $\varphi$-integrable coupling when $t\mapsto f(t)/t$ is integrable at infinity, we observe that they rely on the summability of $(f(C M^k))_{k\geq 1}$ for some constants $C>0$ and $M> 1$. This property is equivalent to the integrability of $t\mapsto f(t)/t$, by monotonicity of this map, see Lemma~\ref{lem:seriesIntegral}.
	
	\paragraph{Acknowledgements.}
	
	This author is partially supported by the Fields Institute for
	Research in Mathematical Sciences
	
	\section{Tail behaviour of cocycles}
	
	This section aims at proving Theorem~\ref{th1} and its corollaries.\par
	One way of estimating the $d_{\La}$-distance between two elements $\ell,\ell'\in\La$ is to count the number of right-translates of F\o lner sets separating $\ell$ and $\ell'$. This is the point of the following lemma. It can be viewed as an improvement of~\cite[Lemma~3.2]{jiaoSharpIteratedlogarithmicThresholds2026} which was not presented as a consequence of almost-invariance of subsets. Moreover, a tiling of the group $\La=\Z^d$ by cubes was needed in the aforementioned paper, Lemmas~\ref{lem:distance},~\ref{lem1thA} and~\ref{lem2thA} below show that we can find a generalization to other groups which does not require the existence of a tiling of $\La$ by F\o lner sets.
	
	\begin{lemma}\label{lem:distance}
		Let $\ell,\ell'\in\La$. Let $U$ be a finite subset of $\La$ such that $\frac{|U|}{|\partial_{\La}U|}\geq n$. Then the number of elements $\la\in\La$ such that $U\lambda$ contains $\ell$ but not $\ell'$ is at most $\min{\left (1,\frac{d_{\La}(\ell,\ell')}{n}\right)}|U|$.
	\end{lemma}
	
	\begin{proof}
		This number, denoted by $N$, is exactly $|(U^{-1}\ell)\setminus (U^{-1}\ell')|$, which is also equal to $|U\setminus (\ell\ell'^{-1}U)|$ since $v\in\La\mapsto \ell v^{-1}\in\La$ is a bijection. From this, we immediately deduce that $N\leq |U|$. It remains to prove that $N\leq\frac{d_{\La}(\ell,\ell')}{n}|U|$. Let $d=|\ell\ell'^{-1}|_{\La}=d_{\La}(\ell,\ell')$, and $s_1,\ldots,s_d\in S_{\La}$ such that $\ell\ell'^{-1}=s_1\ldots s_d$. Using the equality $2|A\setminus B|=|A\ \Delta\ B|$ as soon as $|A|=|B|$, and the fact that $(A,B)\mapsto |A\ \Delta\ B|$ satisfies the triangle inequality, we get:
		$$N\leq \sum_{i=1}^{d}{\big|(s_1\ldots s_{i-1}U)\setminus (s_1\ldots s_{i}U)\big|}=\sum_{i=1}^{d}{\big|(s_1\ldots s_{i-1}U)\setminus (s_1\ldots s_{i}U)\big|}\leq d |\partial_{\La}U|\leq \frac{d}{n}|U|.$$
		This finishes the proof.
	\end{proof}
	
	We now apply the lemma to $\ell=f(\g)$ and $\ell'=f(\g')$, where $\g$ and $\g'$ run over all the pairs of elements at distance one, in a subset $F\subset\G$, and $f\colon F\to\La$ is a map. Lemma~\ref{lem2thA} will apply the result to $f=c(.,x)_{|F}\colon F\to\La$ for every $x\in\XL$, and the final proof of Theorem~\ref{th1} will replace $F$ by the terms of a F\o lner sequence of $\G$.
	
	\begin{lemma}\label{lem1thA}
		Let $F$ be a finite subset of $\G$, and $U$ be a finite subset of $\La$ such that $\frac{|U|}{|\partial_{\La}U|}\geq n$. Let $f\colon F\to\La$ be a map. Then
		$$\frac{1}{|F|}\sum_{\la\in\La}{\frac{|\partial_{\G}f^{-1}(U\la)|}{|U|}}\leq\frac{|\partial_{\G}F|}{|F|}+ \frac{1}{|F|}\sum_{\substack{\g,\g'\in F\\ d_{\G}(\g,\g')=1}}{ \min{\left(1,\frac{d_{\La}(f(\g),f(\g'))}{n}\right)} }.$$
	\end{lemma}
	
	\begin{proof}
		Let $S=\sum_{\la\in\La}{\sum_{\substack{\g,\g'\in F\\ d_{\G}(\g,\g')=1}}{\mathds{1}_{f(\g)\in U\la,\ f(\g')\not\in U\lambda}}}$. By Lemma~\ref{lem:distance}, we get
		\begin{align*}
			S=\sum_{\substack{\g,\g'\in F\\ d_{\G}(\g,\g')=1}}{\sum_{\la\in\La}{\mathds{1}_{f(\g)\in U\la,\ f(\g')\not\in U\lambda}}}&\leq\sum_{\substack{\g,\g'\in F\\ d_{\G}(\g,\g')=1}}{\min{\left (1,\frac{d_{\La}(f(\g),f(\g'))}{n}\right)}}|U|.
		\end{align*}
		The goal is now to find another expression of $S$. Given $\la$, we have
		\begin{align*}
			\partial_{\G}f^{-1}(U\la)=&\left\{(\g,\g')\in\G\times\G\mid d_{\G}(\g,\g')=1,\ \g\in f^{-1}(U\la),\ \g'\not\in f^{-1}(U\la)\right\}\\
			&\\
			=&\left\{(\g,\g')\in\G\times\G\mid d_{\G}(\g,\g')=1,\ \g\in f^{-1}(U\la),\ \g'\not\in F\right\}\\
			&\sqcup \left\{(\g,\g')\in\G\times\G\mid d_{\G}(\g,\g')=1,\ \g\in f^{-1}(U\la),\ \g'\in F\setminus f^{-1}(U\la)\right\}.
		\end{align*}
		Summing the cardinalities over $\la\in\La$, we get
		$$\sum_{\la\in\La}{|\partial_{\G}f^{-1}(U\la)|}= \left(\sum_{\la\in\La}{\sum_{\substack{\g,\g'\in\G\\d_{\G}(\g,\g')=1}}\mathds{1}_{\g\in f^{-1}(U\la),\ \g'\not\in F}}\right)+S.$$
		Using the fact that $\sum_{\la\in\La}{\mathds{1}_{\g\in f^{-1}(U\la)}}=|U|\mathds{1}_{\g\in F}$	for every $\g\in\G$, we finally have
		$$\sum_{\la\in\La}{|\partial_{\G}f^{-1}(U\la)|}= |U|\cdot |\partial_{\G}F|+S.$$
		This equality, together with the upper bound on $S$ found at the beginning of the proof, enables us to conclude, after dividing by $|U|\cdot |F|$.
	\end{proof}

	\begin{lemma}\label{lem2thA}
		Let $(\Omega,X_{\La},\mu)$ be a measure subgroup coupling from $\G$ to $\La$, and denote by $c\colon\G\times X_{\La}\to\La$ the corresponding cocycle. Let $F\subset\G$ and $U\subset\La$ be finite sets, and let $f_x\colon\g\in F \to c(\g,x)\in\La$ for every $x\in X_{\La}$.\par 		
		Then there exists a positive constant $C>0$, independent of $F$ and $U$, such that
		$$\int_{X_{\La}}{\sum_{\la\in\La}{|\partial_{\G}f_x^{-1}(U\la)|}\mathrm{d}\mu(x)}\geq C\frac{|F|\cdot |U|}{\jg(|U|)}.$$
	\end{lemma}
	
	\begin{proof}
		Let $x\in X_{\La}$ and $\la\in\La$ such that $f_x^{-1}(U\la)$ is non-empty. Using the inequality $|f_x^{-1}(U\la)|\geq |f_x(f_x^{-1}(U\la))|$, namely $|f_x^{-1}(U\la)|\geq |U\la\cap f_x(F)|$, and the monotonicity of some map asymptotically equivalent to $t\mapsto t/j_{1,\G}(t)$ (see Theorem~\ref{th:mukherjee}), we get
		$$|\partial_{\G}f_x^{-1}(U\la)|\geq \frac{|f_x^{-1}(U\la)|}{j_{1,\G}(|f_x^{-1}(U\la)|)}\geq \frac{D\cdot |U\la\cap f_x(F)|}{j_{1,\G}(D\cdot |U\la\cap f_x(F)|)}$$
		for some positive constant $D>0$. We now use the inequality $|U\la\cap f_x(F)|\leq |U|$, the monotonicity of the isoperimetric profile and Assumption~$(\star)$  (see Theorem~\ref{th:mukherjee}), to get
		$$|\partial_{\G}f_x^{-1}(U\la)|\geq \frac{E\cdot |U\la\cap f_x(F)|}{j_{1,\G}(|U|)}$$
		for some positive constant $E>0$. We thus get
		$$\sum_{\la\in\La}{|\partial_{\G}f_x^{-1}(U\la)|}\geq\frac{E}{j_{1,\G}(|U|)}\sum_{\la\in\La}{|U\la\cap f_x(F)|}$$
		and a double-counting argument yields
		$$\sum_{\la\in\La}{|U\la\cap f_x(F)|}=\sum_{\la\in\La}{\sum_{\la'\in f_x(F)}{\mathds{1}_{\g\in U\la}}}=\sum_{\la'\in f_x(F)}{|U|}=|f_x(F)|\cdot |U|.$$
		Integrating over $x\in X_{\La}$, we obtain
		$$\int_{X_{\La}}{\sum_{\la\in\La}{|\partial_{\G}f_x^{-1}(U\la)|}\mathrm{d}\mu(x)}\geq \frac{E\cdot |U|}{j_{1,\G}(|U|)}\int_{X_{\La}}{|f_x(F)|\mathrm{d}\mu(x)}$$
		and it remains to bound the integral $\int_{X_{\La}}{|f_x(F)|\mathrm{d}\mu(x)}$ from below. By definition, the $\G$-action admits a fundamental domain, denoted by $\XG$. We assume without loss of generality that $\mu(\XG\cap\XL)>0$ (if it does not hold, then replace $\XG$ by some translate $\g\XG$). We first have
		\begin{align*}
			\int_{X_{\La}}{|f_x(F)|\mathrm{d}\mu(x)}=\sum_{\la\in\La}{\int_{X_{\La}}{\mathds{1}_{\la\in c(F,x)}\mathrm{d}\mu(x)}}&=\sum_{\la\in\La}{\int_{X_{\La}}{\mathds{1}_{x\in \la^{-1}\ast F^{-1}\ast X_{\La}}\mathrm{d}\mu(x)}}\\
			&=\sum_{\la\in\La}{\mu(X_{\La}\cap (\la^{-1}\ast F^{-1}\ast X_{\La}))}\\
			&\geq\sum_{\la\in\La}{\mu(X_{\La}\cap (\la^{-1}\ast F^{-1}\ast (X_{\La}\cap X_{\G})))}.
		\end{align*}
		Since the $\G$-translates of $X_{\G}$ are pairwise disjoint, the set $F^{-1}\ast (X_{\La}\cap X_{\G})$ is the disjoint union of the sets $\g^{-1}\ast (X_{\La}\cap X_{\G})$, over $\g\in F$. We thus obtain
		
		\begin{align*}	
			\int_{X_{\La}}{|f_x(F)|\mathrm{d}\mu(x)}&=\sum_{\g\in F}{\sum_{\la\in\La}{\mu(X_{\La}\cap (\la^{-1}\ast \g^{-1}\ast (X_{\La}\cap X_{\G})))}}\\
			&=\sum_{\g\in F}{\sum_{\la\in\La}{\mu((\la\ast X_{\La})\cap (\g^{-1}\ast (X_{\La}\cap X_{\G})))}}\\
			&=\sum_{\g\in F}{\mu(\g^{-1}\ast (X_{\La}\cap X_{\G}))}\\
			&=|F|\cdot \mu(X_{\La}\cap X_{\G}),
		\end{align*}
		where the second and fourth equalities use the invariance of the measure, and the third one uses the fact that $\Omega$ is the disjoint union of the sets $\la\ast X_{\La}$, over $\la\in\La$. We finally obtain
		$$\int_{X_{\La}}{\sum_{\la\in\La}{|\partial_{\G}f_x^{-1}(U\la)|}\mathrm{d}\mu(x)}\geq C\frac{|F|\cdot  |U|}{j_{1,\G}(|U|)}$$
		with $C=E\cdot\mu(X_{\La}\cap X_{\G})$.
	\end{proof}

	\begin{proof}[Proof of Theorem~\ref{th1}]
		Let $(F_k)_{k\geq 1}$ be a F\o lner sequence of $\G$. Let $x\in X_{\La}$ and $k\geq 1$. By Lemma~\ref{lem1thA} applied to $F=F_k$ and $f=c(.,x)_{|F_k}$, and by Lemma~\ref{lem2thA}, we get
		\begin{align*}
			\frac{C}{j_{1,\G}(|U|)}&\leq \frac{|\partial_{\G}F_k|}{|F_k|}+ \frac{1}{|F_k|}\sum_{\substack{\g,\g'\in F_k\\ d_{\G}(\g,\g')=1}}{\int_{X_{\La}}{ \min{\left(1,\frac{d_{\La}(c(\g,x),c(\g',x))}{n}\right)} \mathrm{d}\mu(x)}}\\
			&\leq \frac{|\partial_{\G}F_k|}{|F_k|}+ \frac{1}{|F_k|}\sum_{\substack{\g\in F_k\\ s\in S_{\G}}}{\int_{X_{\La}}{ \min{\left(1,\frac{d_{\La}(c(\g,x),c(s\g,x))}{n}\right)} \mathrm{d}\mu(x)}}.
		\end{align*}
		The cocycle identity gives $d_{\La}(c(\g,x),c(s\g,x))=|c(s,\g\ast x)|_{\La}$ for every $\g\in F_k$ and $s\in S_{\G}$. By $\G$-invariance of the measure, we get
		$$\frac{C}{j_{1,\G}(|U|)}\leq \frac{|\partial_{\G}F_k|}{|F_k|}+ \sum_{s\in S_{\G}}{\int_{X_{\La}}{ \min{\left(1,\frac{|c(s, x)|_{\La}}{n}\right)} \mathrm{d}\mu(x)}}.$$
		The term $\frac{|\partial_{\G}F_k|}{|F_k|}$ vanishes as $k$ goes to $\infty$. Finally, the inequality holds for any finite subset $U$ such that $|U|/|\partial_{\G}U|\geq n$. We consider such a subset minimizing the cardinality, namely $|U|\simeq \jl^{-1}(n)$. This completes the proof.
	\end{proof}
	
	We now prove Corollaries~\ref{cor1} and~\ref{cor2}.

	\begin{lemma}\label{lemdensity}
		Let $(u_n)$ be a sequence of real numbers, bounded above by $1$. Assume that there exists a map $J\colon \N\to\R_+$ such that $\frac{1}{n}\sum_{1\leq k\leq n}{u_k}\geq \frac{1}{J(n)}$. Let $K>0$. Then for every $n\geq 1$, the set
		$$I=\left\{k\geq 1\ \middle|\ u_k\geq \frac{1}{K J(k)}\right\}$$
		satisfies $\frac{|I\cap [1,n]|}{n}\geq \frac{1}{J(n)}-\frac{1}{Kn}\sum_{1\leq k\leq n}{\frac{1}{J(k)}}$.
	\end{lemma}
	
	\begin{proof}
		Given $n\geq 1$, denoting $I_n=I\cap [1,n]$, we have
		$$\frac{n}{J(n)} \leq\sum_{\substack{1\leq k\leq n\\k\not\in I_n}}{u_k}+\sum_{k\in I_n}{u_k} \leq \sum_{\substack{1\leq k\leq n\\k\not\in I_n}}{\frac{1}{K J(k)}}+\sum_{k\in I_n}{1} \leq \frac{1}{K}\sum_{1\leq k\leq n}{\frac{1}{J(k)}}+|I_n|.$$
		This finishes the proof.
	\end{proof}
	
	\begin{proof}[Proof of
		Corollary~\ref{cor1}]
		By Theorem~\ref{th1}, there exists positive constants $C,D>0$ such that $\frac{1}{n}{\sum_{k=1}^{n}{u_k}}\geq \frac{C}{\jg(\jl^{-1}(Dn))}$, with $u_k\coloneq\frac{1}{|S|}\sum_{s\in S_{\G}}{\mu(|c(s,.)|_{\La}\geq k)}$. By assumption, there exists a positive constant $K>0$ such that
		$$\frac{1}{n}\sum_{1\leq k\leq n}{\frac{C}{j_{1,\G}(\jl^{-1}(Dk))}}\leq \frac{K}{2}\frac{C}{j_{1,\G}(\jl^{-1}(Dn))}$$
		for every $n\geq 1$. Lemma~\ref{lemdensity} finally implies that the set
		$$I=\left\{k\geq 1\ \middle| \ \sum_{s\in S_{\G}}{\mu(|c(s,.)|_{\La}\geq k)}\geq \frac{|S|\cdot C}{K\cdot j_{1,\G}(\jl^{-1}(Dn))}\right\}$$
		satisfies
		\begin{align*}
			\frac{|I\cap [1,n]|}{n}\geq \frac{C}{j_{1,\G}(\jl^{-1}(Dn))}-\frac{1}{Kn}\sum_{1\leq k\leq n}{\frac{C}{j_{1,\G}(\jl^{-1}(Cn))}}&\geq\frac{1}{2}\frac{C}{j_{1,\G}(\jl^{-1}(Dn))}.
		\end{align*}
		This finishes the proof.
	\end{proof}

	\begin{proof}[Proof of Corollary~\ref{cor2}]
		For every $s\in S_{\G}$, we have
		\begin{align*}
			\sum_{k=1}^{n}{\mu(|c(s,.)|_{\La}\geq k)}&=\sum_{\substack{1\leq k\leq n\\ k\geq\frac{n}{a_n}}}{\mu(|c(s,.)|_{\La}\geq k)}+\sum_{\substack{1\leq k\leq n\\ k<\frac{n}{a_n}}}{\mu(|c(s,.)|_{\La}\geq k)}\\
			&\leq n\mu\left(|c(s,.)|_{\La}\geq \frac{n}{a_n}\right)+\frac{n}{a_n}.
		\end{align*}
		We sum over $s\in S_{\G}$ and the inequality provided by Theorem~\ref{th1} enables us to conclude.
	\end{proof}
	
	\section{Integrability threshold}
	
	As mentioned in the introduction, the difficulty in the proof of Theorem~\ref{th2} is to generalize~\cite[Lemma~2.12]{jiaoSharpIteratedlogarithmicThresholds2026} to amenable groups other than free abelian groups. The latter consists in bounding a map from below by a simpler one, written as an expansion in maps of the form $t\mapsto \min{(1,t/u)}$, with $u>0$. Here we opt for an integral expansion which does not require restrictive assumptions.
	
	\begin{lemma}\label{lem:intmin}
		Let $\varphi\colon\R_+\to\R_+$ be a twice differentiable map such that $\varphi(0)=0$ and $\varphi'(t)\underset{t\to\infty}{\longrightarrow}0$. Then for every $t\in\R_+$,
		$$\varphi(t)=\int_0^{\infty}{-u\varphi''(u)\min{\left(1,\frac{t}{u}\right)}\mathrm{d}u}.$$
	\end{lemma}
	
	One can recover this formula naturally. Indeed, if such a decomposition exists, then the coefficient multiplying $\min{(1,t/u)}$ must be $-u\varphi''(u)$. In the proof, we only check that it works with $-u\varphi''(u)$, we do not prove uniqueness of the integral expansion.
	
	\begin{proof}
		Given $t\in\R_+$, we have $\int_0^{\infty}{u\varphi''(u)\min{\left(1,\frac{t}{u}\right)}\mathrm{d}u}=\int_0^{t}{u\varphi''(u)\mathrm{d}u}+t\int_t^{\infty}{\varphi''(u)\mathrm{d}u}$. On the one hand, $\int_t^{\infty}{\varphi''(u)\mathrm{d}u}=-\varphi'(t)$. On the other hand, an integration by parts yields $\int_0^{t}{u\varphi''(u)\mathrm{d}u}=t\varphi'(t)-\int_0^{t}{\varphi'(u)\mathrm{d}u}=t\varphi'(t)-\varphi(t)$. The desired result follows.
	\end{proof}

	\begin{proof}[Proof of Theorem~\ref{th2}]
		In this proof, we write $g\coloneq g_{\G,\La}$. By Theorem~\ref{th1}, there exist positive constants $C,D>0$ such that
		$$\sum_{s\in S_{\G}}{\int_{X_{\La}}{\min{\left (1,\frac{|c(s,x)|_{\La}}{n}\right)\mathrm{d}\mu(x)}}}\geq \frac{C}{\jg(\jl^{-1}(Dn))}$$
		for every $n\geq 1$. Let $C',D'>0$ be positive constants such that $C'\jg(\jl^{-1}(D't))\leq g(t)$ for $t$ greater than some $t_0$ that we assume to be large enough for all the assumptions on $\varphi$, $f$ and $g$ to occur on $[t_0,\infty)$. Let $K\coloneq D'/D$. By Lemma~\ref{lem:intmin} and Fubini Theorem (since $-u\varphi''(u)$ eventually has a constant sign), we have
		\begin{align*}
			\sum_{s\in S_{\G}}{\int_{X_{\La}}{\varphi\left(\frac{|c(s,x)|_{\La}}{K}\right)\mathrm{d}\mu(x)}}&= \int_0^{\infty}{ \left( -u\varphi''(u) \sum_{s\in S_{\G}}{ \int_{X_{\La}}{ \min{\left(1,\frac{|c(s,x)|_{\La}}{Ku}\right)} \mathrm{d}\mu(x) } }\right) \mathrm{d}u }\\
			&\geq I+\int_{t_0}^{\infty}{ \left( -u\varphi''(u) \frac{C}{\jg(\jl^{-1}(KDu))} \right) \mathrm{d}u }\\
			&\geq I+CC'\int_{t_0}^{\infty}{ \left( \frac{-u\varphi''(u)}{g(u)} \right) \mathrm{d}u },
		\end{align*}
		where we cut the integral in two parts and $I$ corresponds to the integral from $0$ to $t_0$. It remains to prove that $\int_{t_0}^{\infty}{ \left( \frac{-u\varphi''(u)}{g(u)} \right) \mathrm{d}u }$ is infinite if $u\mapsto \frac{f(u)}{u}$ is not integrable at infinity.\par
		Let $u\geq t_0$. We have
		$$\frac{-u\varphi''(u)}{g(u)}=-ug''(u)\frac{f(g(u))}{g(u)}-2u g'(u)^2\frac{f'(g(u))}{g(u)}+\Psi(u)$$
		with $\Psi(u)=-ug''(u)f'(g(u))-u g'(u)^2 f''(g(u))$. The first term $-ug''(u)\frac{f(g(u))}{g(u)}$ is bounded below by $\alpha g'(u)\frac{f(g(u))}{g(u)}$. Since $f$ is non-increasing, the term $-2u g'(u)^2\frac{f'(g(u))}{g(u)}$ is bounded below by $0$. We now prove that the integral of $\Psi$ is finite.
		
		\begin{claim*}
			$u g'(u) f'(g(u))\underset{u\to\infty}{\longrightarrow}0$.
		\end{claim*}
		
		Assume that the claim is true, we will prove it at the end. An integration by parts gives
		\begin{align*}
			\int_{t_0}^{\infty}{u g'(u)^2 f''(g(u))\mathrm{d}u}&=\underbrace{\left[u g'(u) f'(g(u))\right]_{t_0}^{\infty}}_{\substack{=-t_0 g'(t_0) f'(g(t_0))\\ \text{ by the claim}}}-\int_{t_0}^{\infty}{ (g'(u)+ug''(u)) f'(g(u))\mathrm{d}u}\\
			&=-t_0 g'(t_0) f'(g(t_0))+\underbrace{\left[ -f(g(u))\right]_0^{\infty}}_{=f(g(0))}-\int_{t_0}^{\infty}{ ug''(u) f'(g(u))\mathrm{d}u},
		\end{align*}
		so we have $\int_{t_0}^{\infty}{\Psi(u)\mathrm{d}u}=t_0 g'(t_0) f'(g(t_0))-f(g(0))$. Therefore, $\int_{t_0}^{\infty}{ \left( \frac{-u\varphi''(u)}{g(u)} \right) \mathrm{d}u }$ is infinite if $\int_{t_0}^{\infty}{ g'(u)\frac{f(g(u))}{g(u)} \mathrm{d}u }$ is infinite, namely if $u\mapsto f(u)/u$ is not integrable at infinity. We finally prove the claim.
		\begin{cproof}
			Since $t\mapsto u^{\alpha}g'(u)$ is eventually non-increasing, the same holds for $g'$, so $g$ is concave. Moreover, $f$ is eventually convex and vanishes at infinity, so it is also eventually non-increasing. This implies that $H\coloneq f\circ g$ is convex, so we have $0\geq H'(u)\geq \frac{H(u)-H(u/2)}{u/2}$. Since $H(t)\underset{t\to\infty}{\longrightarrow}0$, we get $uH'(u)\underset{u\to\infty}{\longrightarrow}0$, so $ug'(u) f'(g(u))\underset{u\to\infty}{\longrightarrow}0$
		\end{cproof}
		This finishes the proof of Theorem~\ref{th2}.
	\end{proof}

	\section{Concrete constructions of couplings in the literature}
	
	The goal is to prove Propositions~\ref{prop2} and~\ref{prop3} stated below. The first one gives a complete description of the possible integrability levels of couplings, for many groups. For the same examples of groups, we show that there exist couplings such that the tail distribution of the cocycles is asymptotically dominated by $\frac{1}{\jg\circ\jl^{-1}}$. This proves that the lower bound provided in Theorem~\ref{th1} is sharp. The proof requires a description of concrete couplings constructed in the literature.
	
	\subsection{The statements to prove}
	 
	Before the statements, let us recall some terminology: given a group $H$, the \textit{lampshuffler} $\shuf{H}$ denotes the semi-direct product $\mathrm{FSym}(H)\rtimes H$, where $\mathrm{FSym}(H)$ denotes the set of permutations $H\to H$ of finite support. The isoperimetric profile of $\shuf{\Z^d}$ is $\simeq\left(\frac{\log{t}}{\log{\log{t}}}\right)^{1/d}$~\cite[Corollary~1.4]{erschlerIsoperimetricInequalitiesShapes2021}.
	
	\begin{proposition}\label{prop2}
		Let $d,\ell\geq 1$ be integers, $F$ a non-trivial finite group, and $\rho\colon\R_+\to\R_+$ a non-decreasing function such that $t\mapsto t/\rho(t)$ is non-decreasing. Let $\G$ and $\La$ be among the following groups:
		\begin{enumerate}
			\item\label{item:1} $\G$ and $\La$ are polynomial growth groups, of growth degree $d+\ell$ and $d$ respectively;
			\item\label{item:2} $\G=F\wr\Z$, $\La=\Z$;
			\item\label{item:3} $\G=F\wr\Z^{d+\ell}$ and $\La=F\wr\Z^{d}$;
			\item\label{item:4} if there exists $g_{\G,\La}\simeq\rho\circ\log$ satisfying the assumptions of Theorem~\ref{th2}, $\G$ is some Brieussel-Zheng diagonal product of isoperimetric profile $\simeq\rho\circ\log$, considered in~\cite{escalierBuildingPrescribedQuantitative2024} to form an orbit equivalence coupling with $\La=\Z$;
			\item\label{item:5} if there exists $g_{\G,\La}\simeq\rho$ satisfying the assumptions of Theorem~\ref{th2}, $\G$ is some Brieussel-Zheng diagonal product of isoperimetric profile $\simeq\rho\circ\log$, considered in~\cite{escalierSoficApproximationsQuantitative2025} to form a measure subgroup coupling with $\La=F\wr\Z$;
			\item\label{item:6} $\G=\shuf{\Z^{\ell}}$, $\La=\Z^d$;
			\item\label{item:7} $\G=\shuf{\Z^{d+\ell}}$, $\La=\shuf{\Z^d}$.
		\end{enumerate}
		Let $\varphi(t)=f(g_{\G,\La}(t))g_{\G,\La}(t)$ as in Theorem~\ref{th2}. Then the following assertions are equivalent:
		\begin{itemize}
			\item there exists a $\varphi$-integrable measure subgroup coupling from $\G$ to $\La$;
			\item $t\mapsto f(t)/t$ is integrable at infinity.
		\end{itemize}
	\end{proposition}
	
	\bigskip
	
	The couplings built for the proof of this statement are orbit equivalence couplings, except for the case~\ref{item:5}. Moreover, all these couplings satisfy the property described in the following proposition.
	
	\begin{proposition}\label{prop3}
		Let $\G$ and $\La$ be groups among the list of examples in Proposition~\ref{prop2}. Then there exists a measure subgroup coupling from $\G$ to $\La$ such that the underlying cocycle $c\colon\G\times X_{\La}\to\La$ satisfies
		$$\sum_{s\in S_{\G}}{\mu(|c(s,.)|_{\La}\geq k)}\preccurlyeq\frac{1}{\jg\circ\jl^{-1}(k)}.$$
	\end{proposition}
	
	\subsection{Methods of construction}
	
	\textit{F\o lner tiling sequences} play a central role in the construction of couplings, such as the ones carried out in~\cite{delabieQuantitativeMeasureEquivalence2022,escalierBuildingPrescribedQuantitative2024,escalierSoficApproximationsQuantitative2025,delabiemathrmLpMeasureEquivalence2025,correiaQuantitativeOrbitEquivalence2026} and that we will use to prove Propositions~\ref{prop2} and~\ref{prop3}.\par 
	A F\o lner sequence $(F_k)_{k\geq 1}$ of an amenable group $\G$ is a \textit{F\o lner tiling sequence} if there exists a sequence $(\Sigma_k)_{k\geq 1}$ of finite subsets of $\G$, called a \textit{F\o lner tiling shift}, such that for every $k\geq 1$, we have $F_{k+1}=\bigsqcup_{\sigma\in\Sigma_k}{F_k\sigma}$. We can also set $F_0=\{1_{\G}\}$ and $\Sigma_0=F_1$.\par
	Assume that $\G$ is finitely generated. We fix a finite generating set $S_{\G}$. Given sequences $(\varepsilon_k)$ and $(R_k)$ of positive real numbers, we say that $(F_k)_{k\geq 1}$ is an $(\varepsilon_k,R_k)$-\textit{F\o lner tiling sequence} if moreover:
	\begin{itemize}
		\item $\mathrm{diam}\ F_k\leq R_k$;
		\item $\forall s\in S_{\G},\ |\partial_{\G} F_k|\leq\varepsilon_k |F_k|$.
	\end{itemize}
	
	We warn the reader that, unlike~\cite{delabieQuantitativeMeasureEquivalence2022}, $F_k$ refers to the F\o lner sets and not the shifts.	Delabie, Koivisto, Le Maître and Tessera introduced this notion for concrete orbit equivalence couplings with quantitative information on cocycle. We state it in the more general setting of measure subgroup.
	
	\begin{theorem}[{\cite[Proposition~6.9]{delabieQuantitativeMeasureEquivalence2022}}]\label{th:FolnerTilingDKLMT}
		Assume that two finitely generated groups $\G$ and $\La$ respectively admit $(\varepsilon_k,R_k)$- and $(\varepsilon'_k,R'_k)$-F\o lner tiling sequences, satisfying $|F_k|=|F'_k|$ for every $k$. Assume that $\varphi\colon\R_+\to\R_+$ is a non-decreasing map such that the series $\sum{\varphi(R'_k)\varepsilon_{k-1}}$ converges. Then there exists a $\varphi$-integrable measure subgroup from $\G$ to $\La$, such that the cocycle $c\colon\G\times X_{\La}\to\La$ satisfies:
		$$\forall k\geq 1,\ \forall s\in S_{\G},\ \mu(|c(s,.)|_{\La}\geq R'_k)\leq\varepsilon_k.$$
	\end{theorem}
	
	\bigskip
	
	Note that the bound on $\mu(|c(s,.)|_{\La}\geq R'_k)$ is not written in~\cite[Proposition~6.9]{delabieQuantitativeMeasureEquivalence2022}, but in its proof.\par 
	If the tiles $F_k$ and $F'_k$ do not have the same cardinality, there exists a more general method, due to Delabie, Koivisto and Tessera~\cite{delabieMeasureEquivalenceSofic2025}, to build a measure subgroup coupling. Note that the underlying coupling has no reason to be an orbit equivalence coupling because of the asymmetry in the conditions. Escalier used this method in~\cite{escalierSoficApproximationsQuantitative2025} to build explicit measure subgroup couplings between Brieussel-Zheng diagonal products and lamplighters over $\Z$. Let us summarize the conditions needed in the aforementioned paper, analogously to Theorem~\ref{th:FolnerTilingDKLMT}.
	
	\begin{theorem}[\cite{delabieMeasureEquivalenceSofic2025}]\label{th:sofic}
		Let $\G$ and $\La$ be finitely generated amenable groups. Let $(F_k)_k$ be a F\o lner sequence of $\G$. Assume that there exists a sequence $(u_k\colon F_k\to\La)_{k\geq 1}$ of injective maps, and sequences $(\varepsilon_k)_{\geq 1}$ and $(R'_k)_{k\geq 1}$ of positive real numbers, such that $(R'_k)$ is increasing and for every $s\in S_{\G}$ and every $k\geq 1$,
		$$\frac{1}{|F_k|}\left|\left\{\g\in F_k\ \middle| \ d_{\La}(u_k(\g),u_k(s\g))\geq R'_k\right\}\right|\leq\varepsilon_k.$$
		Assume finally that $\varphi\colon\R_+\to\R_+$ is a non-decreasing map such that the series $\sum{\varphi(R'_k)\varepsilon_{k-1}}$ converges. Then there exists a $\varphi$-integrable measure subgroup from $\G$ to $\La$, such that the cocycle $c\colon\G\times X_{\La}\to\La$ satisfies:
		$$\forall k\geq 1,\ \forall s\in S_{\G},\ \mu(|c(s,.)|_{\La}\geq R'_k)\leq\varepsilon_k.$$
	\end{theorem}
	
	\bigskip
	
	First, the existence of a $\varphi$-integrable coupling follows from a slightly different form of~\cite[Theorem~1.8]{delabieMeasureEquivalenceSofic2025}. With the notations of the latter, it consists in writing the sum $\sum_{r=0}^{\infty}$ as $\sum_{k}{\sum_{R'_{k-1}<r\leq R'_k}}$, and to bound it from above as in the final proof of~\cite[Theorem~1.3]{escalierSoficApproximationsQuantitative2025} (page 492, before \enquote{First case.}).\par 
	Second, the bound on $\mu(|c(s,.)|_{\La}\geq R'_k)$ is a consequence of the construction in~\cite{delabieMeasureEquivalenceSofic2025}. Indeed, the coupling is built in such a way that $\mu(|c(s,.)|_{\La}\geq R'_k)=\lim_{\mathcal{U}}{\frac{1}{|F_k|}\left|\left\{\g\in F_k\ \middle| \ d_{\La}(u_k(\g),u_k(s\g))\geq R'_k\right\}\right|}$, where $\mathcal{U}$ is a non-principal ultrafilter on $\N$.
	
	\subsection{Proof of the statements}
	
	For each pair of groups described in Propositions~\ref{prop2} and~\ref{prop3}, we will find a coupling using the criteria in Theorem~\ref{th:FolnerTilingDKLMT} or Theorem~\ref{th:sofic}, with parameters $\varepsilon_k$ and $R'_k$ that enable us to conclude. In each case, $\varepsilon_k$ and $\jg\circ\jl^{-1}(R'_k)$ will have the same exponential behaviour. This motivates the following general lemma.
	
	\begin{lemma}\label{lem:seriesIntegral}
		Let $\varphi\colon\R_+\to\R_+$ be an increasing map, of the form $\varphi(t)=f(g(t))g(t)$ where $g\colon\R_+$ is an increasing map and $f$ a non-increasing map. Given $M>1$, let $(\varepsilon_k)_{\geq 1}$ be a sequence of positive real numbers and $(R'_k)_{k\geq 1}$ an increasing sequence of positive integers, such that $\varepsilon_k=O(M^{-k})$ and $g(R'_k)=O(M^k)$. Then the following holds.
		\begin{enumerate}
			\item If $t\mapsto f(t)/t$ is integrable at infinity, then the series $\sum{\varphi(R'_k)\varepsilon_k}$ converges.
			\item If $(\mu_k)$ is a non-increasing sequence of positive real numbers satisfying $\mu_{R'_k}\leq\varepsilon_k$, then $\mu_k=O(1/g(k))$.
		\end{enumerate}
	\end{lemma} 
	
	\begin{proof}
		Let $C,K$ be positive constants such that $\varepsilon_k\leq CM^{-k}$ and $g(R'_k)\leq K M^k$.
		\begin{enumerate}
			\item By monotonicity of $\varphi$ and $g$, we have $\varphi(R'_k)\varepsilon_k\leq f(KM^k)KC$. Moreover, since $t\mapsto f(t)/t$ is non-increasing, we get $\int_{KM^{k-1}}^{KM^{k}}{(f(t)/t)\mathrm{d}t}\geq K(M-1)M^{k-1} f(KM^k)/(KM^k)=\frac{M-1}{M}f(KM^k)$. This finishes the proof of the first point.
			\item Let $n$ and $k$ be a positive integers such that $R'_k\leq n\leq R'_{k+1}$. Since the sequence $(\mu_k)$ is non-increasing, we have $\mu_n\leq\mu_{R'_k}\leq\varepsilon_k\leq CM^{-k}$. Moreover, the monotonicity of $g$ gives: $g(n)\leq g(R'_{k+1})\leq K_2 M^{k+1}$, so $M^{-k}\leq MK_2/g(n)$. We thus get $\mu_n\leq CMK_2/g(n)$.
		\end{enumerate}
		This finishes the proof of the lemma.
	\end{proof}
	
	\begin{proof}[Proof of Propositions~\ref{prop2} and~\ref{prop3}]
		We have $\jg\circ\jl^{-1}(t)\simeq g_{\G,\La}(t)$ where $g_{\G,\La}(t)=t^{\frac{d}{d+\ell}}$ for the cases~\ref{item:1},~\ref{item:3} and~\ref{item:7}, $g_{\G,\La}(t)=\log{t}$ for the case~\ref{item:2}, $g_{\G,\La}(t)=\rho(\log{t})$ for the case~\ref{item:4}, $g_{\G,\La}(t)=\rho(t)$ for the case~\ref{item:5}, and $g_{\G,\La}(t)=\left(\frac{\log{t}}{\log{\log{t}}}\right)^{1/\ell}$ for the case~\ref{item:6}. In each case, the map $g_{\G,\La}$ satisfies the assumptions of Theorem~\ref{th2}. This means that the assumptions of Proposition~\ref{prop2} are not empty. Moreover, since $\jg\circ\jl^{-1}$ satisfies Assumption~$(\star)$, we can assume without loss of generality that $g_{\G,\La}$ is specifically the map that we just set in the different cases, and not an arbitrary map satisfying the assumption of Theorem~\ref{th2}.\par 
		The absence of a $\varphi$-integrable coupling when $t\mapsto f(t)/t$ is not integrable at infinity, is a consequence of Theorem~\ref{th2}.\par 
		We now assume that $t\mapsto f(t)/t$ is integrable at infinity. In each case, we show that there exists a $\varphi$-integrable measure subgroup coupling from $\G$ to $\La$ such that the cocycle satisfies $\sum_{s\in S_{\G}}{\mu(|c(s,.)|_{\La}\geq k)}\preccurlyeq\frac{1}{g(k)}$.
		\begin{itemize}
			\item[Case~\ref{item:1}.] Lemma~4.8 and the final proof of Theorem~1.6 in~\cite{delabiemathrmLpMeasureEquivalence2025} justify that every group of polynomial growth is $\ld^{\infty}$ orbit equivalent to a torsion-free nilpotent group. Composing a coupling with an $\ld^{\infty}$ coupling does not affect the quantitative properties of the cocycle, so we assume without loss of generality that $\G$ and $\La$ are nilpotent and torsion-free. In this special case, the proof of~\cite[Proposition~4.7]{delabiemathrmLpMeasureEquivalence2025} uses Theorem~\ref{th:FolnerTilingDKLMT} with $\varepsilon_{k}=O(2^{-dk})$ and $R'_{k}=O(2^{(d+\ell)k})$. In particular, $g_{\G,\La}(R'_k)=O(2^{dk})$. We apply Lemma~\ref{lem:seriesIntegral} to $M=2^{d}$ and $\mu_k=\mu(|c(s,.)|_{\La}\geq k)$ for every $s\in S_{\G}$, and we are done.
			
			\item[Case~\ref{item:3}.] By~\cite[Corollary~7.3]{delabieQuantitativeMeasureEquivalence2022}, a $\varphi$-integrable orbit equivalence coupling from $\Z^{d+\ell}$ to $\Z^{d}$ provides a $\varphi$-integrable orbit equivalence coupling from $F\wr\Z^{d+\ell}$ to $F\wr\Z^{d}$. Moreover, the cocycles of the new coupling can be easily described in terms of the cocycles of the previous one. It remains to use the coupling of the case~\ref{item:1}, which is in fact an orbit equivalence coupling.
			
			\item[Case~\ref{item:7}.] By~\cite[Theorem~3.3]{correiaQuantitativeOrbitEquivalence2026}, $\shuf{.}$ satisfies the same stability property as in the previous case.
			
			\item[Case~\ref{item:2}.] In the proof of~\cite[Proposition~6.20]{delabieQuantitativeMeasureEquivalence2022}, $\varepsilon_{k-1}=2^{-k}$ and $R'_k=|F|^{2^{k+1}}2^{k+1}$, so we have $\log{R'_k}=O(2^k)$. We finally apply Lemma~\ref{lem:seriesIntegral} to $M=2$.
			
			\item[Case~\ref{item:6}.] In the proof of~\cite[Theorem~4.11]{correiaQuantitativeOrbitEquivalence2026}, the notations $d_1$, $d_2$ and $r$ correspond to $\ell$, $d$ and $1$ in our case. The proof considers $\varepsilon_{k}=d^{-dk}$ and $R_k$ such that $\log{R'_k}\sim d^{d\ell k-1}kd\ell \log{d}$ and $\log{\log{R'_k}}\sim kd\ell \log{d}$. This implies that $g_{\G,\La}(R'_k)=O(d^{dk})$. We apply Lemma~\ref{lem:seriesIntegral} to $M=d^d$.
			
			\item[Case~\ref{item:4}.] The proof of~\cite[Theorem~4.5]{escalierBuildingPrescribedQuantitative2024} considers $\varepsilon_{k}=2\kappa^{-k}$ for some $\kappa>1$, and $R'_k$ equal to some quantity $2|T_k|$, and it is proven that $g_{\G,\La}(R'_k)=O(\kappa^k)$, so the result follows from Lemma~\ref{lem:seriesIntegral} applied to $M=\kappa$.
			
			\item[Case~\ref{item:5}.] Unlike the other cases, we consider a construction which applies Theorem~\ref{th:sofic}. The proof of~\cite[Theorem~1.3]{escalierSoficApproximationsQuantitative2025} considers $\varepsilon_k=O(\kappa^{-k})$ for some $\kappa>1$, $R'_k$ is equal to some quantity $3D_k$, and it is proven that $g_{\G,\La}(R'_k)=O(\kappa^k)$. We conclude in a similar way.
		\end{itemize}
		This finishes the proof of Propositions~\ref{prop2} and~\ref{prop3}.
	\end{proof}

	{\footnotesize
		\bibliographystyle{alphaurl}
		\bibliography{biblio}
	}
	
	{\bigskip
		\footnotesize
		
		\noindent C.~Correia, \textsc{Department of Mathematics and Statistics, University of Ottawa, 150 Louis-Pasteur Pvt, Ottawa, ON, K1N 9A7, Canada}\par\nopagebreak\noindent
		\textit{E-mail address: }\texttt{corentin.correia@math.cnrs.fr}}
	
\end{document}